\pdfoutput=1
\documentclass[10pt]{article}

\usepackage[textwidth=5.5in,textheight=8.6in,centering]{geometry}
\usepackage[section]{placeins}
\usepackage{amsmath,amssymb,amsthm,booktabs,graphicx,microtype}
\usepackage{xcolor}
\definecolor{linkblue}{RGB}{0,70,140}
\usepackage[colorlinks=true,linkcolor=linkblue,citecolor=linkblue,urlcolor=linkblue]{hyperref}

\newtheorem{theorem}{Theorem}
\newtheorem{lemma}[theorem]{Lemma}
\newtheorem{proposition}[theorem]{Proposition}
\newtheorem{corollary}[theorem]{Corollary}

\newcommand{\email}[1]{[\texttt{#1}]}
\newenvironment{keywords}{%
  \par\medskip\noindent\textbf{Keywords.}\ }%
  {\par}
\newenvironment{MSCcodes}{%
  \par\smallskip\noindent\textbf{MSC codes.}\ }%
  {\par}

\newcommand{\dd}{\,\mathrm{d}}
\newcommand{\T}{\mathcal{T}}
\newcommand{\HH}{\mathcal{H}}

\newcommand{\sgn}{\operatorname{sgn}}
\newcommand{\secref}[1]{Section~\ref{#1}}
\newcommand{\doi}[1]{\url{https://doi.org/#1}}

\title{Rest-to-rest control of a variable-length pendulum\\Switching counts and minimum time}

\author{Vladimir Ternovski\thanks{Department of Computational Mathematics and Cybernetics, Shenzhen MSU-BIT University, International University Park Road 1, Shenzhen 518172, China (\email{ternovski@smbu.edu.cn}, \email{kamzolkin@smbu.edu.cn}, \email{ilyutko@smbu.edu.cn}).}
\and Dmitrii Kamzolkin\footnotemark[1]\hspace{0.45em}\thanks{Corresponding author (\email{kamzolkin@smbu.edu.cn}).}
\and Victor Ilyutko\footnotemark[1]}
\date{}

\hypersetup{
  pdftitle={Rest-to-rest control of a variable-length pendulum},
  pdfauthor={Vladimir Ternovski, Dmitrii Kamzolkin, and Victor Ilyutko},
  pdfsubject={Switching counts and minimum time}
}

\begin{document}

\maketitle

\begin{abstract}
We give a global characterization of minimum-time transfers between prescribed non-equilibrium rest states at or below the horizontal for a pendulum controlled by its physical rod length. A direct comparison at fixed bottom momentum proves the optimal switching rule among all admissible length profiles on each monotone half-passage, without using the Pontryagin maximum principle. By excluding rotations and bounding intermediate turns, we reduce the full problem to a finite comparison of strictly convex problems in logarithmic coordinates. Each admissible passage count has a unique fastest control, and every global minimizer is obtained by this comparison. A short reachability calculation provides a baseline for counting switches. In a family reachable with a fixed number of switches, the optimal switch count nevertheless grows logarithmically as the short-to-long length ratio tends to zero; we derive leading asymptotic laws for both the count and the minimum time. A strict comparison of direct and longer routes also yields a target at which distinct controls with different switching counts are the only global minimizers.
\end{abstract}



\section{Introduction}
A pendulum released at $-60^\circ$ reaches $60^\circ$ at rest without a length change. Yet its fastest transfer between these positions uses two changes.
A more pronounced discrepancy arises when the target amplitude is small.
A length change is radial and does not impart angular impulse. Thus shortening the rod at fixed angular momentum increases the angular speed, as when a skater pulls in their arms. Gravity, not the length jump, changes the momentum. At a fixed angle a longer rod gives gravity a larger lever arm and hence a larger torque. The shortest rod is therefore good for moving quickly through the bottom, but a stop still requires gravity to remove the momentum before the prescribed angle is reached.

Why not simply brake on the first ascent? The descent supplies a range of possible bottom momenta, and the ascent to the target can remove only a second range. A direct stop requires those ranges to overlap. Near the smallest reachable target they barely overlap: at the threshold the entire descent must use the short rod and the entire ascent the long rod. The latter ascent then takes nearly a quarter of the long-rod period even for a very small terminal angle. With extra passages, the momentum can be reduced in stages between intermediate turns: each passage can combine long-rod arcs near turns with short-rod travel near the bottom, instead of committing to a long rod throughout the final ascent. The extra travel can then cost less than the time it saves. The direct and three-passage routes are both feasible at the crossover; the equality is between their times, not between their numbers of switches.

Bressan and Motta~\cite{BM,BM1,BM2} studied minimum-time problems for the variable-length pendulum and related Lagrangian systems. Their counterexamples show that the shortest rod need not give the earliest arrival at a prescribed angle. Piccoli~\cite{Piccoli} analyzed the same angular-momentum dynamics and characterized possible switching locations; in his prescribed-angle example, terminal momentum is free. Kunisch and Rao~\cite{KR} treated a related controlled swing in an impulsive formulation, with a terminal set restricting the angle but not the terminal velocity.

Other work changes the length to pump or damp a swing. Lavrovskii and Formal'skii~\cite{LF} optimize the angle at the next turning point of a compound pendulum with a movable mass and friction, rather than the time to a preassigned rest state. Kulkarni~\cite{Kulkarni} and Piccoli and Kulkarni~\cite{PK} study time-optimal swing control and the timing of standing and squatting. The small-angle damping example in~\cite[Sec.~IV]{Kulkarni} concerns the vertical equilibrium, while the pumping objective is to increase amplitude or reach a specified angle. Bryde, Davenport and Mahadevan~\cite{BDM} study active pumping to inversion with biomechanical restrictions on length changes. They report checking the computed solution by direct collocation in CasADi~\cite{CasADi}. Here both a non-equilibrium terminal angle and zero terminal momentum are prescribed, and the length itself, rather than its rate, is the control.

Variable length also serves other purposes. Yakubu, Olejnik and Awrejcewicz~\cite{YOA} review models and applications of variable-length pendula. Anderle et al.~\cite{Anderle} use length control to damp sway; Stein, Parcic and Singh~\cite{SPS} demonstrate both damping and amplification on a laboratory pendulum with active length changes; and Luongo and Casalotti~\cite{LC} compare circular motions under prescribed base and length excitation.

Related minimum-time problems take the oscillator frequency as the control. Andresen et al.~\cite{AHNTS} minimize the time to a prescribed energy of a harmonic oscillator, leaving the terminal phase free. Kamzolkin, Ilyutko and Ternovski~\cite{KIT} study frequency switching in the harmonic problem; Lutz and Privat~\cite{LP} characterize optimal switching of underdamped linear parametric oscillators. The closest comparison is with Ilyutko, Kamzolkin and Ternovski~\cite{IKT}: they already prescribe two nonzero rest angles for a nonlinear oscillator and also decompose the transfer into passages. The difference is not the rest-to-rest endpoint condition. There are three distinctions:
\begin{enumerate}
\item \emph{Dynamics and matching at a switch.} In~\cite{IKT}, changing the frequency changes the restoring coefficient in $\ddot{x}=-\omega(t)^2\sin x$; the angular velocity is continuous. Changing the physical length also changes the moment of inertia. In our model it is $p=r^2\dot\theta$, not $\dot\theta$, that is continuous at a switch. As a result, for a single passage the allowed ratio of squared half-angle sines lies in $[\beta^3,\beta^{-3}]$, with $\beta=s/L$. For frequency-only control matched to the physical pendulum's constant-length frequencies $\sqrt{g/L}$ and $\sqrt{g/s}$, the corresponding interval is $[\beta,\beta^{-1}]$, obtained by matching the bottom velocities.
\item \emph{Time objective.} The change of time in \secref{sec:model} transforms the physical equations to a frequency-control form, but sends the physical duration to $\int r^2\,\mathrm d\sigma$, not to the duration in $\sigma$. An optimizer of the unweighted frequency-control problem need not minimize the physical transfer time.
\item \emph{Global characterization.} The frequency-control analysis in~\cite{IKT} combines the Pontryagin maximum principle with a Bellman decomposition and restricts attention to trajectories without phase wrapping. Here the half-passage rule is proved by direct comparison of physical times, and the elimination of complete rotations is part of the proof. Strict convexity for a fixed passage count and a finite global comparison yield all minimizers. This allows us to prove the tie between distinct optimal switch counts and the asymptotic growth law for the physical pendulum.
\end{enumerate}

The switching structure is proved by direct comparison, not inferred from a necessary extremal condition. We first remove complete rotations without increasing the time. For a descent to the bottom, fix the momentum there and use the angle as the independent variable. Bounds on the slope of squared momentum give a pointwise upper envelope. It is attained by using the long rod near the turn and the short rod near the bottom. A larger momentum alone would not prove a shorter physical time, since the time integrand also contains the square of the length. The chord inequality in Lemma~\ref{lem:half} handles this factor and proves that the envelope attains the unique minimum among all admissible lengths on the descent. Time reversal gives the corresponding ascent comparison.

The global argument then proceeds in two steps. The half-passage cost is strictly convex in logarithmic coordinates, so after confining the intermediate amplitudes, we obtain a unique fastest transfer for each feasible passage count. Comparing finitely many of these minima yields the global optimum. The elementary reachability count in Theorem~\ref{th:reach} is used as a baseline for comparison with the optimal counts in Theorem~\ref{th:global}. A mixed derivative of the half-passage cost controls how the advantage of a direct passage changes with the target angle (Lemma~\ref{lem:singlecross}). Proposition~\ref{prop:tie} uses this comparison to identify the unique target where both a two-switch and a six-switch control are globally optimal. Theorem~\ref{th:growth} quantifies how far the reachability and optimal switching counts can diverge.

\section{Model and reachability}\label{sec:model}
A point mass moves on a massless telescoping rod of measurable length $r(\tau)\in[s,L]$, with $0<s<L$.
The angle $\theta$ is measured from the downward vertical. Gravity has acceleration $g>0$, and the radial actuator exerts no torque about the pivot.
Dots denote derivatives with respect to physical time $\tau$.
For smooth lengths, the equation is $r^2\ddot\theta+2r\dot r\dot\theta=-gr\sin\theta$.
By the product rule the left-hand side is $\mathrm d(r^2\dot\theta)/\mathrm d\tau$.
Thus with angular momentum per unit mass $p=r^2\dot\theta$ the equation takes the form below, which also defines the dynamics for measurable lengths (with the differential equations holding almost everywhere):
\begin{equation}\label{eq:sys}
 \dot\theta=p/r^2,\qquad \dot p=-gr\sin\theta,\qquad
 (\theta,p)(0)=(\theta_A,0),\quad(\theta,p)(T)=(\theta_B,0).
\end{equation}
Angles are taken modulo $2\pi$, with representatives in $(-\pi,\pi]$.
Both state variables are absolutely continuous. At a jump of $r$ from $r_-$ to $r_+$ with $p\ne0$, the one-sided angular velocities satisfy $\dot\theta_+/\dot\theta_-=(r_-/r_+)^2$.
We impose no rate limit or cost on length changes. Endpoint lengths are free, and a switch means a genuine interior jump between arcs of positive duration. Controls equal almost everywhere are identified.
The final condition requires an instantaneous stop. A nonvertical angle cannot be held at rest by radial actuation alone.

\paragraph{Change of time and preservation of the objective.}
Define
\[
 \sigma(\tau)=\int_0^\tau r(u)^{-2}\dd u,\qquad
 \sigma_f=\sigma(T),\qquad \tilde r(\sigma)=r(\tau(\sigma)).
\]
The bounds $0<s\le r\le L$ make $\sigma$ strictly increasing and both $\sigma$ and its inverse $\tau(\sigma)$ Lipschitz.
Writing $\tilde\theta=\theta\circ\tau$ and $\tilde p=p\circ\tau$ and applying the chain rule to \eqref{eq:sys} gives, almost everywhere,
\[
 \frac{\mathrm d\tilde\theta}{\mathrm d\sigma}=\tilde p,\qquad
 \frac{\mathrm d\tilde p}{\mathrm d\sigma}=-g\tilde r^3\sin\tilde\theta,\qquad
 T=\int_0^{\sigma_f}\tilde r(\sigma)^2\dd\sigma .
\]
In particular, the cubic factor comes from multiplying $\dot p$ by $\mathrm d\tau/\mathrm d\sigma=\tilde r^2$.
The terminal value $\sigma_f$ is free and corresponds to reaching $(\theta_B,0)$.
Conversely, for any admissible solution of the transformed equations with the same endpoint states, set
$\tau(\sigma)=\int_0^\sigma\tilde r(v)^2\dd v$ and compose the transformed states and control with its inverse.
The chain rule recovers \eqref{eq:sys} with duration $\tau(\sigma_f)$.
The correspondence is one-to-one (up to equality of controls almost everywhere), including for length jumps, since no derivative of the control is used.
It preserves each trajectory's physical duration. Thus minimizing the weighted integral is equivalent to minimizing $T$ in \eqref{eq:sys}; minimizing $\sigma_f$ alone would change the objective.

For any measurable control the state equation is uniformly Lipschitz in the state. The two vertical rest states are equilibria for every control, so uniqueness in both time directions excludes a transfer between either of them and a different state. Identical endpoints allow $T=0$.
For the remaining transfers set
\begin{equation}\label{eq:notation}
 \beta=s/L,\quad k=\beta^3,\quad c=\beta^2,\quad D=1-k,\quad
 \mathsf{a}_i=\sin^2(|\theta_i|/2)\quad(i=A,B).
\end{equation}
Throughout, $\tau$ denotes physical time, and $\mathsf{a}=\sin^2(\phi/2)\in(0,1)$ is the \emph{amplitude coordinate} of a rest state at angle $\pm\phi$; the horizontal corresponds to $\mathsf{a}=1/2$.

The following elementary consequence of the energy jump relation serves as a preliminary reachability result. It counts switches but makes no claim about transfer time.
\par\nopagebreak[4]
\begin{theorem}[Fewest switches for reachability]\label{th:reach}
Let $0<|\theta_A|,|\theta_B|<\pi$. Among all piecewise constant lengths, the least number of switches is zero if $\mathsf{a}_A=\mathsf{a}_B$. Otherwise it equals
\begin{equation}\label{eq:reach}
 S_{\rm reach}=2n_{\rm run}-1,\qquad
 n_{\rm run}=\left\lceil\frac{|\log(\mathsf{a}_B/\mathsf{a}_A)|}{\log(1/k)}\right\rceil .
\end{equation}
The bound is attained using only $s$ and $L$.
\end{theorem}
\begin{proof}
On a constant-length arc, divide the mechanical energy per unit mass, $p^2/(2r^2)+gr(1-\cos\theta)$, by the scale $gr$. The resulting dimensionless energy
\[
 J=\frac{p^2}{2gr^3}+1-\cos\theta
\]
is conserved. It satisfies $J\ge1-\cos\theta$ and equals $2\mathsf{a}$ at a rest state with amplitude coordinate $\mathsf{a}$. At a jump, continuity of $(\theta,p)$ gives
\begin{equation}\label{eq:jump}
 J_+=\nu J_-+(1-\nu)(1-\cos\theta),
 \qquad \nu=(r_-/r_+)^3 .
\end{equation}
Time reversal changes the sign of $p$ and exchanges the endpoints, so it suffices to consider $\mathsf{a}_B<\mathsf{a}_A$.

\emph{Lower bound.} A shortening has $\nu>1$ and cannot reduce $J$, because $J_+-J_-=(\nu-1)\bigl(J_--(1-\cos\theta)\bigr)\ge0$. A lengthening has $\nu<1$ and gives $J_+\ge\nu J_-$.
In a maximal run of consecutive lengthenings the factors $\nu$ telescope to a product at least $k$. Thus $j$ such runs imply $2\mathsf{a}_B\ge k^j\,2\mathsf{a}_A$. We need at least $n_{\rm run}$ runs and at least $n_{\rm run}-1$ shortenings between them, hence at least $2n_{\rm run}-1$ switches.

\emph{Construction.} Start at length $s$. Lengthen to $L$ at the bottom and shorten to $s$ at the next turn. By \eqref{eq:jump} the first change multiplies $J$ by $k$ and the second leaves it unchanged. After $n_{\rm run}-1$ such pairs the required remaining factor lies in $[k,1)$. During the next descent, $1-\cos\theta$ decreases continuously from the current $J$ to zero, so by \eqref{eq:jump} the value of $J$ after a lengthening to $L$ ranges continuously from $J$ to $kJ$. Hence there is a position at which a final lengthening sets $J=2\mathsf{a}_B$. The resulting constant-length orbit visits both turning angles $\pm|\theta_B|$ in finite time, since $\mathsf{a}_B<1$. This uses $2(n_{\rm run}-1)+1$ switches. Equal amplitudes need only a constant-length arc.
\end{proof}

\section{Reduction to monotone half passages}\label{sec:reduction}
A \emph{passage} runs between consecutive rest states. Its first part is a descent to a bottom and its last part an ascent from a bottom.
Between these parts there may be full bottom-to-bottom rotations. A passage without rotations has just one bottom crossing and joins opposite sides of the downward vertical. Each descent or ascent is called a \emph{half passage}.

This decomposition is well defined, and every transfer consists of finitely many passages. At a nonvertical rest state the torque $-gr\sin\theta$ has a strict sign in a neighborhood, so $p$ changes sign there and the motion leaves toward the bottom. Between zeros of $p$ the lifted angle is strictly monotone. On a downhill leg $|p|$ increases, so a turn can occur only on an uphill leg, after a bottom crossing.
An infinite sequence of zeros of $p$ on a finite time interval would accumulate at a rest state, contradicting either the strict sign of the torque or uniqueness at a vertical equilibrium. The lifted angle has bounded total variation on any finite interval, so the number of complete rotations is finite as well.

\subsection{The angular coordinate and removal of rotations}
On an arc between a rest angle of magnitude $\phi\in(0,\pi)$ and the adjacent bottom, put
\[
 \mathsf{a}=\sin^2(\phi/2),\qquad q=\sin^2(\theta/2),\qquad
 \rho=r/L,\qquad P(q)=p^2/(4gL^3),\qquad e=P(0).
\]
Here $P$ is the scaled squared angular momentum and $e$ its bottom value.
We measure time in units of $\tau_g=\sqrt{L/g}$, so $\T=T/\tau_g$.
On the moving part of the arc, \eqref{eq:sys} gives
\begin{equation}\label{eq:angle}
 P'(q)=-\rho(q)^3,\qquad P(\mathsf{a})=0,\qquad
 \T_{\rm half}=\int_0^{\mathsf{a}}\frac{\eta(q)\,\rho(q)^2}{\sqrt{P(q)}}\dd q,
 \qquad \eta(q)=\frac1{2\sqrt{q(1-q)}} .
\end{equation}
For an ascent one reads the same formulas backward. The change of variable
is valid on compact interior subarcs. Integrating $P'=-\rho^3$ gives
$P(q)=\int_q^\mathsf{a}\rho(\xi)^3\dd\xi$ for a measurable length policy.
On each constant-length arc this reduces to $P(q)+\rho^3q=\mathrm{const}$.
The bound $P(q)\ge k(\mathsf{a}-q)$ ensures integrability at the turn.
At the bottom we obtain
\begin{equation}\label{eq:energy}
 k\mathsf{a}\le e\le \mathsf{a} .
\end{equation}
Every such $e$ is attainable, for instance by the constant $\rho=(e/\mathsf{a})^{1/3}$. At a common bottom the two half passages must have equal $e$ and the same sign of $p$.

Geometrically, a full rotation returns to the same downward vertical on the circle. We need not preserve how many times the rod has gone around the pivot: only the endpoint angle modulo $2\pi$ and its momentum are prescribed. The replacement below skips that detour while matching the signed momentum needed for the final ascent. It is not a shortcut for a task with prescribed winding number.

\begin{lemma}[Removal of rotations]\label{lem:rotation}
Every passage containing one or more complete rotations has a strictly faster replacement with the same rest endpoints and no rotation.
\end{lemma}
\begin{proof}
Let $e_1,e_2$ denote the first and last bottom values in the passage. Both exceed $k$: integrating $P'=-\rho^3\le-k$ between a bottom ($q=0$) and the adjacent top ($q=1$) gives $e\ge P(1)+k$, and a top crossing has nonzero momentum.
Reverse time if necessary so that $e_1\ge e_2$. On the initial descent the function $P(q)+kq$ is continuous and nonincreasing in $q$, since its derivative is $k-\rho^3\le0$. It equals $e_1$ at the bottom and $k\mathsf{a}<k$ at the turn. Because $k<e_2\le e_1$, there is a point $q_0\in[0,\mathsf{a})$ at which it equals $e_2$. Keep the original control down to $q_0$ and set $\rho=\beta$ for the rest of the descent. The new tail has
\[
 P_{\rm new}(q)=e_2-kq,\qquad 0\le q\le q_0 .
\]
It reaches the bottom with exactly the signed momentum required for the original final ascent, because the direction of motion does not change within a passage. The identification of angles modulo $2\pi$ permits this join.

On the last descent from the top of a deleted rotation, $P_{\rm old}(q)\le e_2-kq$ and $\rho^2\ge c$. By \eqref{eq:angle} this descent alone takes at least
\[
 \int_0^1\frac{c\,\eta(q)}{\sqrt{e_2-kq}}\dd q
 \;>\;\int_0^{q_0}\frac{c\,\eta(q)}{\sqrt{e_2-kq}}\dd q ,
\]
and the right-hand side is the duration of the new tail; the inequality is strict because $q_0<1$. The other deleted arcs only add time. This also covers $e_1=e_2$, when $q_0=0$ and the join is made at the first bottom.
\end{proof}

\subsection{The fastest half passage at prescribed momentum}
For a prescribed bottom momentum, the graph of $P$ has two upper bounds: one obtained by working back from the turn using the strongest torque, and one obtained by working up from the bottom using the weakest torque. Their intersection explains why an optimal descent uses $L$ near the turn and $s$ near the bottom. The chord comparison below shows why this maximal momentum profile also minimizes physical time, despite the length factor in the time integral.

\begin{lemma}[Momentum comparison]\label{lem:half}
Let $0<\mathsf{a}\le1/2$ and $k\mathsf{a}\le e\le \mathsf{a}$. Among all descents from the turn $\mathsf{a}$ with bottom value $e$, the unique fastest one, up to changes of the length on a null set, has the scaled squared momentum profile
\begin{equation}\label{eq:profile}
 P_*(q)=\min\{\mathsf{a}-q,e-kq\},\qquad q_s=(\mathsf{a}-e)/D .
\end{equation}
It starts with length $L$ and changes to $s$ at $q_s$. At $e=k\mathsf{a}$ or $e=\mathsf{a}$ the whole descent has length $s$ or $L$, respectively.
\end{lemma}
\begin{proof}
Integrating $-P'=\rho^3\in[k,1]$ from both endpoints gives $P\le P_*$ for every admissible descent. The profile $P_*$ is attained by the two indicated lengths. To compare times, take the chord of $v^{2/3}$ on $[k,1]$. Concavity gives
\[
 \rho^2\ge a_{\rm ch}\rho^3+b_{\rm ch},\qquad
 a_{\rm ch}=\frac{1-c}{D},\qquad b_{\rm ch}=\frac{c-k}{D}>0 ,
\]
with equality at the two extreme lengths, hence along $P_*$. Substitute this inequality in \eqref{eq:angle} and use $\rho^3/\sqrt P=-P'/\sqrt P=-2(\sqrt P)'$. With $\Delta=\sqrt{P_*}-\sqrt P\ge0$, integration by parts yields
\begin{equation}\label{eq:chord}
 \T_{\rm half}-\T_*
 \ \ge\ -2a_{\rm ch}\int_0^\mathsf{a}\eta'(q)\Delta(q)\dd q
       +b_{\rm ch}\int_0^\mathsf{a}\eta(q)\left(\frac1{\sqrt{P(q)}}-
                          \frac1{\sqrt{P_*(q)}}\right)\dd q\ \ge\ 0 .
\end{equation}
Indeed $\Delta=O(q)$ at zero because both profiles have the same positive bottom value and bounded slopes, while $\eta(q)=O(q^{-1/2})$, and $\Delta(\mathsf{a})=0$. The boundary terms therefore vanish. The first integral is nonnegative because $\Delta\ge0$ and $\eta'\le0$ on $(0,1/2]$; this is where the hypothesis $\mathsf{a}\le1/2$ enters. The second is nonnegative because $P\le P_*$ and $b_{\rm ch}>0$, and it vanishes only if $P=P_*$, by continuity. Equation~\eqref{eq:angle} then fixes the length almost everywhere.
\end{proof}

This comparison proves sufficiency for the switch direction identified in the lower quadrants by Piccoli~\cite{Piccoli}. In particular it handles the two constant-length limits without a multiplier argument.

\section{The half-passage time and its convexity}\label{sec:half}
Write $w=e/\mathsf{a}\in[k,1]$ and put
\begin{equation}\label{eq:uv}
 u=\sqrt{(1-w)/D},\qquad v=\sqrt{1-u^2},\qquad
 \chi=\sqrt{k/w}\,u,\qquad f(z)=(1-\mathsf{a}z^2)^{-1/2}.
\end{equation}
The substitution $q=\mathsf{a}z^2$ in \eqref{eq:angle} gives the dimensionless optimal half time
\begin{equation}\label{eq:H}
 H(\mathsf{a},w)=
 \underbrace{\int_u^1\frac{f(z)}{\sqrt{1-z^2}}\dd z}_{A(\mathsf{a},w)}
 +\underbrace{c\int_0^u\frac{f(z)}{\sqrt{w-kz^2}}\dd z}_{B(\mathsf{a},w)} .
\end{equation}
The terms give the times at $L$ and $s$. We use the elliptic parameter $m$
(the squared modulus). With
$F(\psi\mid m)=\int_0^\psi(1-m\sin^2 t)^{-1/2}\dd t$ and $K(m)=F(\pi/2\mid m)$,
\begin{equation}\label{eq:ell}
 A=K(\mathsf{a})-F(\arcsin u\mid \mathsf{a}),\qquad
 B=\sqrt{\beta}\,F(\arcsin\chi\mid \mathsf{a}w/k).
\end{equation}
The substitutions are $z=\sin t$ and $z=\sqrt{w/k}\sin t$, respectively.
In the second integral $(\mathsf{a}w/k)\sin^2t\le \mathsf{a}u^2\le \mathsf{a}$ even if the parameter $\mathsf{a}w/k$ exceeds one.
Thus both transformed integrands, before the factor $\sqrt\beta$, are
bounded by $(1-\mathsf{a})^{-1/2}$, in particular by $2/\sqrt3$ for $0\le \mathsf{a}\le1/4$.
Rescaling both angular intervals linearly to $[0,1]$ gives continuous
integrands including their interval lengths. Hence $H$ extends continuously
to $[0,1/2]\times[k,1]$, with $H(0,w)=\arcsin v+\sqrt\beta\,\arcsin\chi$.

\begin{theorem}[Convexity of the half time]\label{th:convex}
For every $0<\beta<1$, the function
\[
 \HH(x,y)=H(\exp x,\exp y),\qquad
 x\le\log(1/2),\qquad \log k\le y\le0 ,
\]
is strictly convex. Its Hessian is positive definite for $\log k<y<0$.
In the coordinates $x=\log \mathsf{a}$, $\ell=\log e$ the function
$h(x,\ell)=\HH(x,\ell-x)$ satisfies $h_{x\ell}<0$ in the interior.
\end{theorem}
\begin{proof}
We derive the first derivatives, then explain how the Hessian estimates in
Appendix~\ref{app:hessian} imply both claims. Here $H$ always takes $(\mathsf{a},w)$
as its arguments, $\HH$ takes $(x,y)=(\log \mathsf{a},\log w)$, and $h$ takes
$(x,\ell)=(\log \mathsf{a},\log e)$.
Subscripts $x,y$ on $A,B$ denote differentiation after passing to logarithms. Define
\[
 \Pi=\frac{f(u)}{2Duv}.
\]
Differentiating the moving boundary in \eqref{eq:H} gives $A_y=w\Pi$.
In $B_y$, integrate the derivative of the denominator by parts using
$\bigl(z/\sqrt{w-kz^2}\bigr)'=w(w-kz^2)^{-3/2}$ and $zf'(z)=2f_x(z)$. The result is
\begin{equation}\label{eq:derivatives}
 B_y=-c\Pi+B_x,\qquad
 \HH_y=(w-c)\Pi+B_x,\qquad
 \HH_x=A_x+B_x>0 .
\end{equation}
The integrals $A_x,B_x$ are bounded for fixed $\beta$ by \eqref{eq:ell}, since $\mathsf{a}\le1/2$. Thus $\HH_y$ tends to $-\infty$ as $w\downarrow k$ and to $+\infty$ as $w\uparrow1$.
For the second derivatives, the normalized Hessian in \eqref{eq:hessian}
has entries $C_A+C_B$, $C_B+\delta$, and $C_B+M$, with
$C_A,C_B>0$ and $\delta=w-c$. The estimate \eqref{eq:M} gives $M>\delta$;
thus $h_{x\ell}=\HH_{xy}-\HH_{yy}=\Pi Q(\delta-M)<0$.
For $w\ge c$, the appendix proves $C_A M>\delta^2$ and adds the
positive semidefinite rank-one term with coefficient $C_B$.
For $w<c$, the determinant is bounded below by
$(c-w)^2[\tfrac23(R+R^{-1})-1]>0$, where $R=v/\sqrt w>0$.
The first diagonal entry is positive in both cases. This proves strict
convexity on every nontrivial segment whose relative interior has $k<w<1$.
On the two remaining faces, $H(\mathsf{a},k)=\sqrt\beta\,K(\mathsf{a})$ and $H(\mathsf{a},1)=K(\mathsf{a})$ are strictly convex in $\log \mathsf{a}$, by differentiating their positive integrands twice.
\end{proof}

\subsection{Free bottom momentum and the amplitude bound}
For $0<\mathsf{a}\le1/2$, denote the unique optimal bottom value by $e_*(\mathsf{a})=\mathsf{a} w_*(\mathsf{a})$. It is specified by the scalar equation
\begin{equation}\label{eq:free}
 (w_*-c)\Pi+B_x=0,\qquad k<w_*<c ,
\end{equation}
where $\Pi$ and $B_x$ are evaluated at $(\mathsf{a},w_*)$. Existence, uniqueness and the strict upper bound follow from Theorem~\ref{th:convex}, the endpoint derivatives and $B_x>0$.
The map $e_*(\mathsf{a})$ is strictly increasing, since implicit differentiation of $h_\ell(x,\log e_*)=0$ gives
\[
 \frac{\mathrm d\log e_*}{\mathrm d x}=-\frac{h_{x\ell}}{h_{\ell\ell}}>0 .
\]

\begin{lemma}[Confinement]\label{lem:clip}
Suppose $\mathsf{a}_{\max}=\max(\mathsf{a}_A,\mathsf{a}_B)\le1/2$. Any nonrotating transfer with an intermediate amplitude coordinate greater than $\mathsf{a}_{\max}$ can be strictly shortened while keeping its number of passages. All replacement amplitudes are at most $\mathsf{a}_{\max}$.
\end{lemma}
\begin{proof}
For an arbitrary half passage, including one starting above the horizontal, use $q=\mathsf{a}z^2$ and write $\rho(z)$ for its length policy in the new coordinate. Then
\begin{equation}\label{eq:scale}
 G(z)=P(\mathsf{a}z^2)/\mathsf{a}=\int_z^1 2\xi\rho(\xi)^3\dd\xi,\quad
 w=G(0),\quad
 \T_{\rm half}=\int_0^1\frac{\rho(z)^2\dd z}{\sqrt{G(z)}\sqrt{1-\mathsf{a}z^2}} .
\end{equation}
Reducing $\mathsf{a}$ at fixed $\rho(z)$ preserves $w$ and strictly reduces duration.

Replace each turn coordinate $\mathsf{a}$ by $\min(\mathsf{a},\mathsf{a}_{\max})$ and each bottom value $e$ by $\min(e,e_*(\mathsf{a}_{\max}))$. Consider one half at a time.
If $\mathsf{a}\le \mathsf{a}_{\max}$ and $e$ decreases, the new value is at least $e_*(\mathsf{a})$ and lies within $[k\mathsf{a},\mathsf{a}]$. The optimal half time cannot increase, by convexity in $\log e$.

If $\mathsf{a}>\mathsf{a}_{\max}$, first scale the half to $\mathsf{a}_{\max}$ by \eqref{eq:scale}.
The resulting bottom value $e'=\mathsf{a}_{\max} e/\mathsf{a}$ belongs to
$[k\mathsf{a}_{\max},\mathsf{a}_{\max}]$ and satisfies $e'\le e$.
Put $e_c=e_*(\mathsf{a}_{\max})$ and denote the prescribed replacement by
$\widehat e=\min(e,e_c)$. If $e_c\le e$, then $\widehat e=e_c$.
In particular, $\widehat e$ may be smaller than $e'$ in this case.
If $e_c>e$, then $e'\le\widehat e=e<e_c$.
In both cases $\widehat e$ belongs to the closed interval with endpoints
$e'$ and $e_c$, so it is feasible. By convexity in $\log e$ and minimality
at $e_c$, the optimal half time at $\widehat e$ does not exceed the
optimal half time at $e'$, which by Lemma~\ref{lem:half} is itself no
greater than the duration of the scaled half. The strict saving from
scaling is retained.

Now replace every half by the optimal half passage of Lemma~\ref{lem:half}
at its new pair of turn coordinate and bottom value. Both sides of a bottom
use the same $\widehat e$ and the sign of the momentum is unchanged, so the
halves join with matching signed momenta. The new transfer has the same
number of passages, is no slower than the original, and is strictly faster
because at least one turn was scaled.
\end{proof}

\begin{corollary}[Symmetric endpoints]\label{cor:sym}
For $-\alpha$ to $\alpha$, $0<\alpha\le\pi/2$, set $\mathsf{a}=\sin^2(\alpha/2)$. The unique minimum time and the magnitudes of the two switching angles are
\begin{equation}\label{eq:sym}
 T_{\min}=2\sqrt{L/g}\,H(\mathsf{a},w_*(\mathsf{a})),\qquad
 \theta_s=2\arcsin\sqrt{\mathsf{a}(1-w_*(\mathsf{a}))/D}.
\end{equation}
The switches are $L\to s$ at $-\theta_s$ and $s\to L$ at $\theta_s$.
\end{corollary}
\begin{proof}
Every path has an initial descent and a final ascent. Each costs at least the free half time. The optimal descent and its reflected time reverse match at the bottom, giving equality. Any motion between the two halves adds time. Uniqueness follows from Lemma~\ref{lem:half} and \eqref{eq:free}.
\end{proof}

\section{The global switching rule}\label{sec:global}
Let the endpoints be distinct with $0<|\theta_A|,|\theta_B|\le\pi/2$.
For $N$ passages without rotations let $\mathsf{a}_0=\mathsf{a}_A$, $\mathsf{a}_N=\mathsf{a}_B$, and write $\mathsf{a}_i$ for the $N-1$ intermediate turn coordinates. Denote the $N$ bottom values by $e_i$, indexed from $1$. Put $x_i=\log \mathsf{a}_i$ and $\ell_i=\log e_i$. Define the convex program
\begin{align}
 \T_N&=\min\ \sum_{i=1}^N\{h(x_{i-1},\ell_i)+h(x_i,\ell_i)\},
 \label{eq:program}\\[-2pt]
 x_i&\le\log \mathsf{a}_{\max}\quad(0<i<N),\qquad
 \log k\le\ell_i-x_j\le0\quad (j=i-1,i).
 \notag
\end{align}
The endpoints are fixed. Each inequality pair $\log k\le\ell_i-x_j\le0$
describes one half passage, joining bottom $i$ to turn $j=i-1$ or $j=i$.
A feasible passage reverses the side of the turn. Therefore the admissible positive integers satisfy
\begin{equation}\label{eq:admissible}
 (-1)^N=\sgn(\theta_A\theta_B),\qquad
 k^N\le \mathsf{a}_B/\mathsf{a}_A\le k^{-N}.
\end{equation}

\begin{theorem}[Minimum time and all optimal switch counts]\label{th:global}
Let the endpoints be distinct with $0<|\theta_A|,|\theta_B|\le\pi/2$. For each $N$ satisfying \eqref{eq:admissible}, program~\eqref{eq:program} has a unique minimizer. Its control is the unique fastest transfer with $N$ passages.
Let $U_{\rm ref}$ be the dimensionless duration of any feasible transfer and put
\begin{equation}\label{eq:H0}
 H_0(w)=\arcsin v+\sqrt\beta\,\arcsin\chi,\qquad \mu=H_0(c).
\end{equation}
It suffices to consider the finite set $\mathcal I$ of integers satisfying \eqref{eq:admissible} and $2N\mu\le U_{\rm ref}$.
The unrestricted minimum time is $\sqrt{L/g}\min_{N\in\mathcal I}\T_N$.
For each $N$ attaining this minimum in dimensionless units, the switch count is
\begin{equation}\label{eq:count}
 S_N=
 \begin{cases}
  2N, & k^N<\mathsf{a}_B/\mathsf{a}_A<k^{-N},\\
  2N-1, & \mathsf{a}_B/\mathsf{a}_A\in\{k^N,k^{-N}\}.
 \end{cases}
\end{equation}
Every minimum-time control is obtained in this way.
\end{theorem}

\begin{proof}
\emph{Feasibility and existence.}
Lemma~\ref{lem:rotation} removes rotations and Lemma~\ref{lem:clip} bounds the turns, each with strict improvement whenever a change is needed.
Adjacent intervals $[k\mathsf{a}_{i-1},\mathsf{a}_{i-1}]$ and $[k\mathsf{a}_i,\mathsf{a}_i]$ overlap exactly when $k\le \mathsf{a}_i/\mathsf{a}_{i-1}\le1/k$. Multiplication gives the ratio bounds in \eqref{eq:admissible}. Conversely, take
\[
 \mathsf{a}_i=\mathsf{a}_A^{1-i/N}\mathsf{a}_B^{i/N}
\]
and choose $e_i$ in each overlap. The alternating signs and the common momenta give a feasible path by Lemma~\ref{lem:half}. The log domain is closed and bounded, since $\mathsf{a}_i\ge k^i \mathsf{a}_A$ and $e_i\ge k\mathsf{a}_i$. The objective is continuous there. It is strictly convex because the map from the $2N-1$ variables to all pairs $(x_j,\ell_i-x_j)$ in the sum is affine and injective, and Theorem~\ref{th:convex} applies to each summand. The minimizing states and the associated half passages are unique.

\emph{Finite comparison.}
Equation~\eqref{eq:H} gives $H(\mathsf{a},w)\ge H(0,w)=H_0(w)$. At $\mathsf{a}=0$ the logarithmic derivative in $w$ is $(w-c)/(2Duv)$, so $H_0$ has its minimum at $c$. This proves the lower bound $2N\mu$. A starting upper bound is available without solving any program. Take the smallest admissible $N_0$ and the geometric interpolation above, using constant lengths on the halves. A half of constant length $\rho L$ and turn coordinate $\mathsf{a}$ takes $\sqrt\rho\,K(\mathsf{a})\le K(\mathsf{a}_{\max})$ by \eqref{eq:angle}, so one can use $U_{\rm ref}=2N_0 K(\mathsf{a}_{\max})$.
To prove attainment in the class of measurable controls, take any
feasible control of dimensionless duration at most $U_{\rm ref}$.
The rotation and amplitude comparisons replace it, if necessary, by a
no-slower transfer within the amplitude bound. The new transfer has an
index in $\mathcal I$, since its duration is at least $2N\mu$.
At its own intermediate states and bottom values, Lemma~\ref{lem:half}
bounds its time from below by the objective in \eqref{eq:program}, and
hence by $\T_N$. Conversely, the minimizing coordinates of each
nonempty program are realized by concatenating the half-passage
controls of Lemma~\ref{lem:half}. These controls are piecewise constant
and therefore measurable. Taking the smallest of their finitely many
times attains the infimum over all measurable controls; controls above
$U_{\rm ref}$ cannot improve it. Strictness of the rotation and amplitude
comparisons, and uniqueness at prescribed bottom momentum, show that
every minimum-time control must arise from a minimizing program.

\emph{Switch count.}
If the ratio inequalities are strict, the geometric interpolation admits bottom values strictly inside both adjacent intervals. From any feasible point with a boundary value $w=k$ or $w=1$, move on the log segment toward this strictly feasible choice. The derivative of each active half time in this direction tends to $-\infty$ at the initial point by \eqref{eq:derivatives}. The $x$ derivatives and the remaining interior terms are bounded. Hence no such point minimizes. Each half then has exactly one switch, by Lemma~\ref{lem:half}. Across every bottom the length remains $s$ and across every turn it remains $L$, which gives $2N$ switches.

If $\mathsf{a}_B/\mathsf{a}_A=k^N$, all adjacent ratios equal $k$. Each passage must use $s$ throughout the descent and $L$ throughout the ascent. Switching occurs at all $N$ bottoms and all $N-1$ intermediate turns, which gives $2N-1$ switches. Time reversal gives the other equality case.
\end{proof}

\subsection{Recovering angles and times}\label{sec:times}
In the strict case, let $\theta_{s,i,j}$ be the signed switch angle on the half adjacent to turn $j$ at crossing $i$. Its magnitude is
\begin{equation}\label{eq:angles}
 |\theta_{s,i,j}|=2\arcsin\sqrt{(\mathsf{a}_j-e_i)/D},\qquad j=i-1,i ,
\end{equation}
and its sign is that of the rest angle $\theta_j$. In particular
$D(\cos\theta_{s,i,i}-\cos\theta_{s,i,i-1})=\cos\theta_i-\cos\theta_{i-1}$
within that passage. This relates adjacent switch angles without assuming a geometric law for the angles or times.

Number the halves $j_{\rm h}=1,\ldots,2N$ chronologically and evaluate $(A_{j_{\rm h}},B_{j_{\rm h}})$ from \eqref{eq:ell} at their respective $(\mathsf{a}_j,e_i/\mathsf{a}_j)$. The physical switch time is
\begin{equation}\label{eq:times}
 \tau_{j_{\rm h}}=\sqrt{L/g}\left[\sum_{i_{\rm h}<j_{\rm h}}(A_{i_{\rm h}}+B_{i_{\rm h}})+
 \begin{cases}
 A_{j_{\rm h}},&j_{\rm h}\ \text{odd},\\
 B_{j_{\rm h}},&j_{\rm h}\ \text{even}.
 \end{cases}\right]
\end{equation}
For a saturated ratio, sum the successive constant half times and count only the interior joins. Formula~\eqref{eq:count} becomes a rule for the fewest switches among time minimizers by taking the smallest $S_N$ over all indices attaining the minimum.

\section{How far the switching counts can differ}\label{sec:counts}

\subsection{When two and six switches give the same minimum time}\label{sec:tie}
Strict convexity gives a unique optimum for each feasible passage count.
To decide when two counts can share the global minimum, we compare their
costs as the target moves away from the downward vertical. The comparison
with a direct passage is monotone.

\begin{lemma}[Single crossing]\label{lem:singlecross}
Fix $0<\beta<1$, $0<\mathsf{a}_A\le1/2$ and a target on the opposite side.
Write $x_A=\log \mathsf{a}_A$, $x_B=\log \mathsf{a}_B$ and $d=-\log k$, and let $W_N(x_B)$ denote
the dimensionless minimum $\T_N$ for this fixed start. For every odd
$N\ge3$,
\begin{equation}\label{eq:singlecross}
 x_B\longmapsto W_1(x_B)-W_N(x_B)
 \quad\text{is continuous and strictly decreasing on }[x_A-d,x_A].
\end{equation}
In particular, for $k\mathsf{a}_A\le \mathsf{a}_B\le \mathsf{a}_A$ a direct passage can tie the
optimum for a given larger odd passage count at most once.
\end{lemma}

\begin{proof}
\emph{Continuity.}
Let $n\in\{1,N\}$ and let $Z$ collect the log coordinates of the $n$-passage
program \eqref{eq:program}. Treat $x_B=x_n\in[x_A-d,x_A]$ as an additional
variable; the constraint at each intermediate turn is $x_i\le x_A$, because
$\mathsf{a}_{\max}=\mathsf{a}_A$. The joint feasible set in $(x_B,Z)$ is a compact
convex polytope, since $k^i\mathsf{a}_A\le \mathsf{a}_i\le \mathsf{a}_A$ and $k\mathsf{a}_i\le e_i\le \mathsf{a}_i$
uniformly in $x_B$. Each section is nonempty, including at the endpoints,
by \eqref{eq:admissible}. Compactness and continuity of the objective
give lower semicontinuity of $W_n$ by taking subsequential limits of
minimizers.

For the converse, choose a minimizer $Z_0$ at $x_{B,0}$ and a feasible $Z_1$
at a fixed $x_{B,1}$ on the side of approach. Interpolate linearly in the
logarithmic coordinates. For $x_B$ between $x_{B,0}$ and $x_{B,1}$, the point
\[
 Z(x_B)=(1-\varepsilon)Z_0+\varepsilon Z_1,\qquad
 \varepsilon=(x_B-x_{B,0})/(x_{B,1}-x_{B,0}),
\]
is feasible at $x_B$ by convexity and converges to $Z_0$ as $x_B\to x_{B,0}$.
This gives upper semicontinuity from each available side, including at the
endpoints.

\emph{The cost of one passage.}
For log amplitudes $x,z\le\log(1/2)$ with $|x-z|<d$, the least cost of
a single passage is
\[
 \Phi(x,z)=\min_{\max(x,z)-d\le\ell\le\min(x,z)}
           \{h(x,\ell)+h(z,\ell)\}.
\]
The two halves share the bottom value $e=\exp\ell$. The minimizer
$\ell_*(x,z)$ is unique and interior by Theorem~\ref{th:global}.
Its defining equation is $h_\ell(x,\ell_*)+h_\ell(z,\ell_*)=0$.
Theorem~\ref{th:convex} gives $h_{\ell\ell}>0$, so the implicit function
theorem applies. Differentiating first the minimum and then the defining
equation gives $\Phi_2(x,z)=h_x(z,\ell_*)$ and
\begin{equation}\label{eq:passagemixed}
 \Phi_{12}(x,z)=
 -\frac{h_{x\ell}(x,\ell_*)\,h_{x\ell}(z,\ell_*)}
 {h_{\ell\ell}(x,\ell_*)+h_{\ell\ell}(z,\ell_*)}<0 .
\end{equation}
The subscripts $1,2$ refer to the arguments of $\Phi$. The sign follows
from $h_{x\ell}<0$. At the horizontal the integral formulas give
one-sided derivatives by continuity. On the diagonal, symmetry gives
$h_\ell(x_A,\ell_*(x_A,x_A))=0$, so \eqref{eq:derivatives} yields
\[
 \Phi_2(x_A,x_A)=\HH_x(x_A,\ell_*(x_A,x_A)-x_A)>0.
\]

\emph{Intermediate turns stay strictly below $x_A$.}
Fix $x_A-d<x_B\le x_A$ and take the optimal turns for $W_N(x_B)$. Each passage
realizes its own minimum $\Phi$ because its bottom value can be optimized
independently. All turns have log amplitude at most $x_A$ by
Lemma~\ref{lem:clip}. Since $k^N<\mathsf{a}_B/\mathsf{a}_A<k^{-N}$, the proof of Theorem~\ref{th:global}
gives $|x_i-x_{i-1}|<d$ for each passage.
If an intermediate turn had log amplitude $x_A$ and neighbors $x_-,x_+\le x_A$,
the derivative of its two incident costs with respect to that turn would be
\[
 \Phi_2(x_-,x_A)+\Phi_2(x_+,x_A)\ge 2\Phi_2(x_A,x_A)>0
\]
by the symmetry of $\Phi$ and \eqref{eq:passagemixed}. A small decrease of this turn
would preserve feasibility and lower the cost. Thus every intermediate
turn has log amplitude strictly below $x_A$.

\emph{Monotonicity.}
Take $x_A-d<x_{B,1}<x_{B,2}\le x_A$, and let $z<x_A$ be the penultimate log amplitude
of the minimizer at $x_{B,2}$. Throughout $[z,x_A]\times[x_{B,1},x_{B,2}]$ the arguments
of $\Phi$ differ by less than $d$, since $x_A-x_{B,1}<d$ and $x_{B,2}-z<d$.
Keep the first $N-1$ passages of this minimizer and replace the last
passage by an optimal one from $z$ to $x_{B,1}$. This gives
$W_N(x_{B,1})\le W_N(x_{B,2})-\Phi(z,x_{B,2})+\Phi(z,x_{B,1})$.
Integrating \eqref{eq:passagemixed} over the rectangle now yields
\[
\begin{aligned}
 W_1(x_{B,2})-W_1(x_{B,1})
 &=\Phi(x_A,x_{B,2})-\Phi(x_A,x_{B,1})\\
 &<\Phi(z,x_{B,2})-\Phi(z,x_{B,1})\\
 &\le W_N(x_{B,2})-W_N(x_{B,1}),
\end{aligned}
\]
so the difference decreases strictly on $(x_A-d,x_A]$. Continuity extends
the strict comparison to $x_A-d$ by inserting any intermediate point
between $x_A-d$ and the larger argument.
\end{proof}

\begin{proposition}[A two- versus six-switch tie]\label{prop:tie}
Let $\beta=1/16$ and $\theta_A=-60^\circ$. There is exactly one target
$\theta_B\in(0,90^\circ]$ at which a two-switch control and a six-switch
control both minimize time. At this target there are exactly two
time-minimizing controls up to equality almost everywhere.
\end{proposition}
\begin{proof}
Set $\mathsf{a}_A=1/4$ and $\mathsf{a}_B=\lambda^3\mathsf{a}_A$, so $0<\lambda\le2^{1/3}$.
Lemma~\ref{lem:rotation} strictly shortens every passage containing a
complete rotation. In an optimal transfer each passage between consecutive
rest states crosses the bottom once and ends on the opposite side.
Hence $N$ is odd. By \eqref{eq:count}, two and six switches require
$N=1$ and $N=3$, respectively. For $\lambda<\beta$ the direct passage is
infeasible by \eqref{eq:admissible}.

\emph{Uniform bounds for $\beta\le\lambda\le1$.}
With $C_\beta=1+\beta+\beta^2$, equation~\eqref{eq:H0} and $\arcsin z\ge z$ give
\[
 \mu=\arcsin\frac{\beta}{\sqrt{C_\beta}}
     +\sqrt\beta\,\arcsin\sqrt{\frac{\beta(1+\beta)}{C_\beta}}
     \ge\frac{\beta(1+\sqrt{1+\beta})}{\sqrt{C_\beta}}
     >\frac{2\beta}{\sqrt{C_\beta}}.
\]
Thus $\T_N\ge 10\mu\ge20/\sqrt{273}>6/5$ for $N\ge5$, since $9\cdot273<2500$.

Take three passages with $\mathsf{a}_i=\lambda^i\mathsf{a}_A$
and assign the descent and ascent ratios
\[
 w_-=\beta^2\sqrt\lambda\in[\beta^{5/2},\beta^2],\qquad
 w_+=\beta^2/\sqrt\lambda\in[\beta^2,\beta^{3/2}].
\]
Both intervals lie in $(k,1)$ and $\mathsf{a}_{i-1}w_-=\mathsf{a}_iw_+$, so the bottom
momenta match. Since $w-v^2=k(1-w)/D\ge0$ and $u\le1$, \eqref{eq:H} gives
\begin{equation}\label{eq:squeeze}
 H_0(w)\le H(\mathsf{a},w)\le\frac{H_0(w)}{\sqrt{1-\mathsf{a}}}
 \le\frac{\arcsin\sqrt w+\sqrt\beta\,\arcsin\sqrt{k/w}}{\sqrt{1-\mathsf{a}}} .
\end{equation}
Set $t=|\log\lambda|/4\in[0,\log2]$ and $\phi_\gamma(t)=\arcsin(\gamma\exp t)$.
Summing the two upper-bound numerators in \eqref{eq:squeeze} over the
descent and the ascent of one passage gives
\[
 \phi_\beta(t)+\phi_\beta(-t)
 +\sqrt\beta\,\bigl[\phi_{\sqrt\beta}(t)+\phi_{\sqrt\beta}(-t)\bigr].
\]
For $\gamma\in\{\beta,\sqrt\beta\}$ and $|t|\le\log2$,
\[
 0<\gamma\exp|t|\le\beta^{1/4}=\tfrac12<1,\qquad
 \phi_\gamma''(t)=\frac{\gamma\exp t}{(1-\gamma^2\exp 2t)^{3/2}}>0 .
\]
Each pair $\phi_\gamma(t)+\phi_\gamma(-t)$ is even and convex, hence
nondecreasing in $|t|$. The weights $1$ and $\sqrt\beta$ are positive,
so the sum is largest at $t=\log2$, that is, at $\lambda=\beta$.
Using $\mathsf{a}_i\le1/4$ for the six halves gives
\[
 \T_3\le 2\sqrt3\left(\arcsin\frac1{32}
       +\frac54\arcsin\frac18+\frac{\pi}{24}\right)
 <\frac{139}{120}<\frac65 .
\]
Indeed $\arcsin x\le8x/\sqrt{63}$ for $0\le x\le1/8$.
With $\sqrt{63}>15/2$, $\sqrt3<7/4$ and $\pi<22/7$, the upper bound
is strictly less than $(7/2)(1/5+11/84)=139/120$.

\emph{Existence and uniqueness for $\beta\le\lambda\le1$.}
Write $\Delta_{13}(\lambda)=\T_1-\T_3$. At $\lambda=\beta$ the only feasible
bottom value for a direct passage is $e=k\mathsf{a}_A=\mathsf{a}_B$. The descent uses $s$
and the ascent uses $L$. The ascent alone costs $H(\mathsf{a}_B,1)=K(\mathsf{a}_B)\ge\pi/2$
with elliptic parameter $m=\mathsf{a}_B$, whereas $\T_3<139/120$,
so $\Delta_{13}(\beta)>0$. At $\lambda=1$ the fastest free descent and its
reflected time reverse realize $\T_1$ by Corollary~\ref{cor:sym}.
The first and last halves of any three-passage transfer together cost
at least $\T_1$, and the four remaining halves each cost at least $\mu$.
Thus $\Delta_{13}(1)\le-4\mu<0$.

Since $x_B=x_A+3\log\lambda$ increases from $x_A-d$ to $x_A$,
Lemma~\ref{lem:singlecross} with $N=3$ shows that $\Delta_{13}$ is continuous
and strictly decreasing on $[\beta,1]$. The intermediate value theorem
now gives exactly one zero in $(\beta,1)$.

\emph{Larger targets.}
For $1<\lambda\le2^{1/3}$, take a single passage with common bottom
value $e=c\sqrt{\mathsf{a}_A \mathsf{a}_B}$. Since $1<\mathsf{a}_B/\mathsf{a}_A=\lambda^3\le2$, the two
ratios $w=e/\mathsf{a}_j$ are $c\lambda^{3/2}$ and $c\lambda^{-3/2}$.
Both lie in $[c/2,2c]\subset(k,1)$. Thus
\[
 \sqrt w\le\sqrt2\,\beta,\qquad
 \sqrt{k/w}\le\sqrt{2\beta}.
\]
Both upper bounds are below $1/2$ at $\beta=1/16$.
Using $\arcsin z\le 2z/\sqrt3$ for $0\le z\le1/2$ and
$\mathsf{a}_j\le1/2$ in \eqref{eq:squeeze} gives
\[
 H(\mathsf{a}_j,w)\le\frac{2\sqrt2}{\sqrt3}
 \left(\sqrt w+\sqrt\beta\sqrt{k/w}\right)
 \le\frac{2\sqrt2}{\sqrt3}\bigl(\sqrt2\,\beta+\sqrt2\,\beta\bigr)
 =\frac{8\beta}{\sqrt3}.
\]
Adding the two halves gives
$\T_1\le16\beta/\sqrt3=1/\sqrt3<12/\sqrt{273}\le6\mu\le\T_3$.
This excludes any further tie up to the horizontal.

\emph{Exactly two global minimizers.} At the tie, $\T_1=\T_3<6/5$, whereas $\T_N>6/5$ for every admissible $N\ge5$.
Since $k<\mathsf{a}_B/\mathsf{a}_A<1$, both $N=1$ and $N=3$ satisfy
$k^N<\mathsf{a}_B/\mathsf{a}_A<k^{-N}$. Theorem~\ref{th:global} gives a unique minimizer
for each count, with $2N$ switches. These are exactly the two global
minimizers.
\end{proof}

\paragraph{Location of the tie.}
Appendix~\ref{app:cert} bounds the two optimal times at $\lambda=0.100123$ and $0.100124$.
The resulting sign change of $\Delta_{13}$ and the relation $\theta_B=2\arcsin(\lambda^{3/2}/2)$ give
\begin{equation}\label{eq:tiebracket}
 \boxed{\,1.81527^\circ<\theta_B<1.81530^\circ\,}.
\end{equation}

\begin{figure}[!t]
\centering
\includegraphics[width=\linewidth]{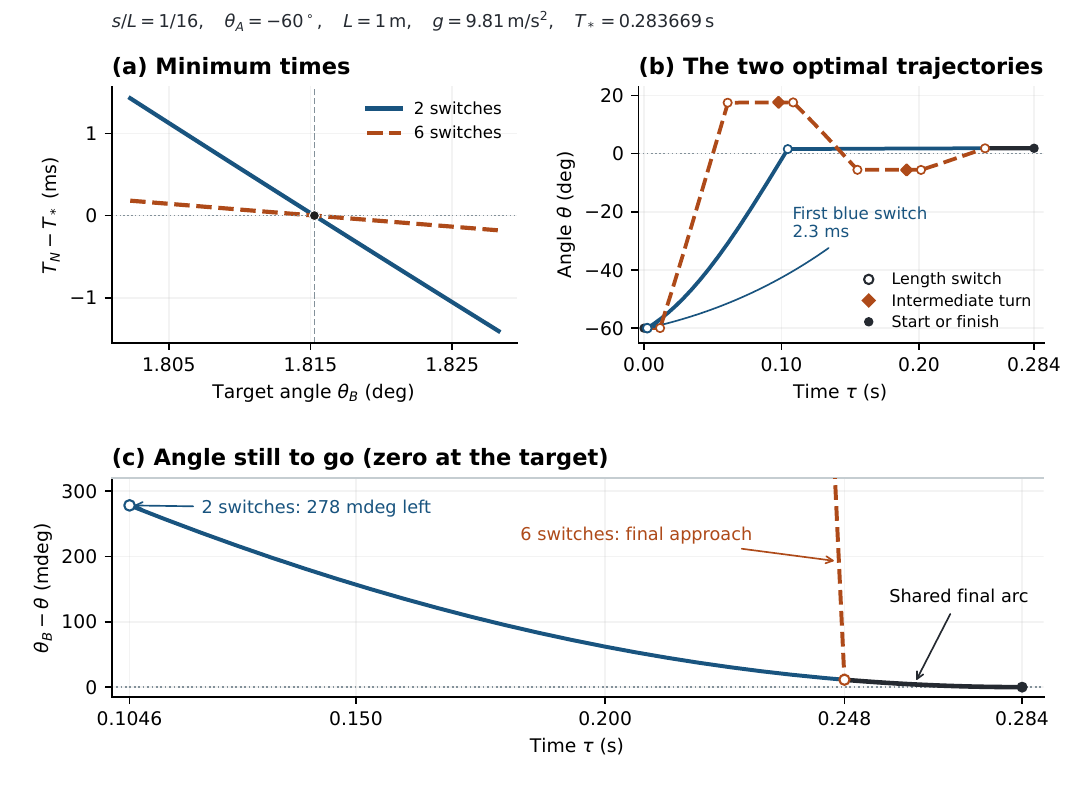}
\caption{The two globally optimal trajectories at the tie of
Proposition~\ref{prop:tie}, for $L=1$ m, $s=1/16$ m and $g=9.81$ m/s$^2$.
Blue solid lines: two switches; orange dashed lines: six switches; black: the
arc shared by both. (a) The black dot marks where the one- and three-passage minimum times cross, at
$\theta_B\simeq1.815272863^\circ$. The ordinate is the physical time
difference $T_N-T_*$ in milliseconds, where $T_N=\sqrt{L/g}\,\T_N$ and
$T_*$ is the common minimum. (b) Both trajectories on a common time axis.
The first switch of the two-switch control occurs at $2.3$ ms. At its
second switch ($\tau\simeq0.10455$ s, $\theta\simeq1.537^\circ$) the
extension to $L$ divides $\dot\theta$ by $256$, so the remaining rise to
$1.815^\circ$ is barely visible on this scale. (c) The remaining angle
$\theta_B-\theta$ on that final ascent, in millidegrees
($1\,\mathrm{mdeg}=10^{-3}$ degree); it equals $278$ mdeg at the second
switch. The shared arc begins at the last switch of the six-switch control
($\tau\simeq0.2480$ s).}
\label{fig:tiecomparison}
\end{figure}

\begin{figure}[!t]
\centering
\includegraphics[width=.94\linewidth]{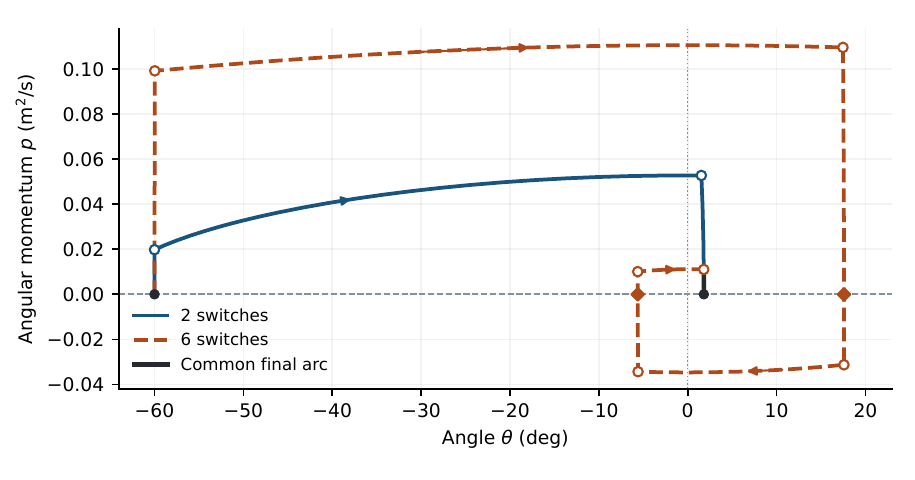}
\includegraphics[width=.94\linewidth]{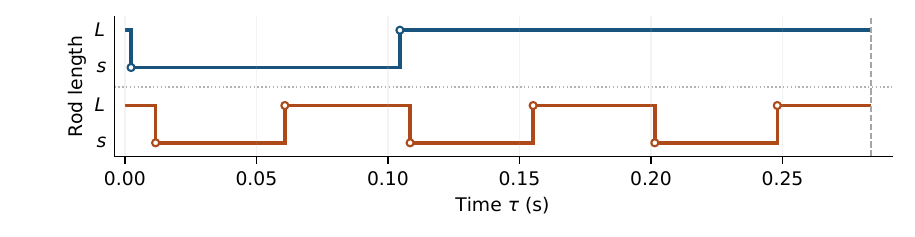}
\caption{Phase portraits (top) and length schedules (bottom) of the two
global minimizers of Fig.~\ref{fig:tiecomparison}. The state $(\theta,p)$
is continuous at the open switch markers; filled diamonds mark intermediate
turns. The nearly vertical portions are continuous arcs traversed over a
small change in angle, not jumps in momentum. The shared final arc is drawn
once, in black, and ends at $(\theta_B,0)$. In the lower panel the upper
blue trace has two switches and the lower orange trace has six. The traces
are offset vertically for legibility; both use the same lengths $s$ and $L$.}
\label{fig:tiephase}
\end{figure}

\paragraph{The two trajectories at the tie.}
Figures~\ref{fig:tiecomparison} and~\ref{fig:tiephase} show the two optimal
controls and the local crossing of the optimal times. For illustration
take $L=1$ m, $s=1/16$ m and $g=9.81$ m/s$^2$.
Solving the stationarity conditions of \eqref{eq:program} numerically gives
$\theta_B\simeq1.815272863^\circ$ and the common physical time
$T_*\simeq0.283669277$ s, that is, $\T_*\simeq0.88848$. The three-passage
trajectory turns at approximately $+17.589^\circ$ and $-5.628^\circ$ before
stopping; the one-passage trajectory has no intermediate turn. The two
paths share their final long-rod arc: after the last switch of the
six-switch control, at $\tau\simeq0.2480$ s, both have length $L$, and backward
uniqueness from the common terminal state and time shows that they coincide
from then on.

At a switch with nonzero momentum the extension from $s$ to $L$ preserves
$p$ and divides the angular velocity by $(L/s)^2=256$, which produces the
corners of the angle traces. (This is a jump in angular velocity, not in
natural frequency: the small-amplitude frequencies at fixed lengths satisfy
$\omega_L/\omega_s=\sqrt{s/L}=1/4$.) An independent integration of
\eqref{eq:sys} along the plotted constant-length arcs recovers the common
rest endpoint to numerical precision. The figures only illustrate the
comparison. Uniqueness and optimality are proved in
Proposition~\ref{prop:tie}; its last step shows that the plotted controls
are the only global minimizers, because every admissible $N\ge5$ takes more
than $6/5$ in dimensionless time.

\subsection{A logarithmic law with one-switch reachability}
The gap can grow without bound. In this family the target approaches the bottom as the length ratio decreases. Write $N_\beta$ for the number of passages of any global minimizer, and define the dimensionless minimum $\T_{\min}=T_{\min}\sqrt{g/L}$ from the physical minimum $T_{\min}$.

\begin{theorem}[Logarithmic growth of the optimal switch count]\label{th:growth}
Fix $0<\mathsf{a}_A\le1/2$ and prescribe opposite sides with $\mathsf{a}_B=\beta^3\mathsf{a}_A$. One switch suffices for reachability at every $\beta\in(0,1)$. Let $z_*>0$ be the unique root of $z\tanh z=1$. As $\beta\downarrow0$,
\begin{equation}\label{eq:asympt}
 \frac{N_\beta}{\log(1/\beta)}\longrightarrow\frac{3}{4z_*},
 \qquad
 \frac{\T_{\min}}{\beta\log(1/\beta)}
     \longrightarrow\frac{3\cosh z_*}{z_*}.
\end{equation}
In particular, the switch count on every fastest transfer is asymptotic to $3\log(1/\beta)/(2z_*)$.
\end{theorem}
\begin{proof}
Reachability follows from \eqref{eq:reach}. Put $\Lambda=\log(1/\beta)$ and $\xi(w)=\tfrac12\log(w/\beta^2)$.
Since $D<1$, we have $v\ge\sqrt{w-k}\ge\sqrt w-\sqrt k$ and $u\ge\sqrt{1-w}\ge1-w$. With $\arcsin z\ge z$ in \eqref{eq:H0} this gives
\[
 H_0(w)\ge\sqrt w+\frac{\beta^2}{\sqrt w}-\beta^{3/2}-\beta^2
          =2\beta\cosh\xi(w)-\beta^{3/2}-\beta^2 .
\]
Let $w_{i,-}=e_i/\mathsf{a}_{i-1}$ and $w_{i,+}=e_i/\mathsf{a}_i$.
Since $w_{i,+}/w_{i,-}=\mathsf{a}_{i-1}/\mathsf{a}_i$, the sum of the $2N$ signed arguments $-\xi(w_{i,-})$ and $\xi(w_{i,+})$ telescopes to $\tfrac12\log(\mathsf{a}_A/\mathsf{a}_B)=3\Lambda/2$.
Summing the bound for $H\ge H_0$ over the $2N$ halves and using the evenness and convexity of $\cosh$ (Jensen's inequality) yield
\begin{equation}\label{eq:jensen}
 \T_N\ge 4\beta N\cosh\!\left(\frac{3\Lambda}{4N}\right)
               -2N(\beta^{3/2}+\beta^2).
\end{equation}

For any fixed $\gamma>0$, take odd $N$ with $N/\Lambda\to\gamma$. Put $\lambda=\exp(-3\Lambda/N)$, $\mathsf{a}_i=\mathsf{a}_A\lambda^i$ and choose $w_{i,\pm}=\beta^2\lambda^{\mp1/2}$. These ratios are feasible for all sufficiently small $\beta$, because $\lambda$ tends to a number strictly between zero and one. Uniformly for bounded $\xi$,
\[
 H_0(\beta^2\exp(2\xi))=2\beta\cosh\xi+O(\beta^2).
\]
This follows by expanding the two arcsines in \eqref{eq:H0}, whose arguments are $\beta\exp(\xi)(1+O(\beta))$ and $\sqrt\beta\exp(-\xi)(1+O(\beta^2))$.
The sum of $(1-\mathsf{a}_i)^{-1/2}-1$ is bounded independently of $N$ along this construction, since $\mathsf{a}_i$ decreases geometrically.
Equation~\eqref{eq:squeeze} therefore gives an upper bound matching \eqref{eq:jensen} to leading order. Along these indices,
\[
 \frac{\T_N}{\beta \Lambda}\ \longrightarrow\
 \Psi(\gamma)=4\gamma\cosh\!\left(\frac{3}{4\gamma}\right).
\]

Bound~\eqref{eq:jensen} divided by $\beta \Lambda$ tends to infinity if $N/\Lambda$ tends to zero or infinity. The upper construction thus keeps $N_\beta/\Lambda$ in a compact subinterval of $(0,\infty)$ for small $\beta$. Applying the two bounds to subsequences shows that every limit point minimizes $\Psi$. Differentiation gives the unique minimizer $3/(4z_*)$, proving \eqref{eq:asympt}. Eventually $N_\beta>1$, so the strict case of \eqref{eq:count} applies.
\end{proof}

\section{Two transfers from \texorpdfstring{$-60^\circ$}{-60 degrees}}\label{sec:example}
Let $g=9.81\ \mathrm{m\,s^{-2}}$, $s=0.5\ \mathrm{m}$ and $L=1\ \mathrm{m}$, so $k=1/8$. For a target of $60^\circ$, \eqref{eq:free} and \eqref{eq:sym} give $\theta_s\simeq55.683698^\circ$ and $T_{\min}\simeq0.619127421$ s. Here no switch is needed for reachability.

For the target $15^\circ$, the ratio $\mathsf{a}_B/\mathsf{a}_A\simeq0.068148$ lies strictly between $k^2$ and $k$. By Theorem~\ref{th:reach}, three switches are necessary and sufficient for reachability. The direct passage is infeasible because the intervals in \eqref{eq:energy} are disjoint.
Thus $N\ge3$. Every $N\ge5$ takes at least $10\mu\sqrt{L/g}>2.84$ s. The three-passage trial in Appendix~\ref{app:cert} takes less than $1.841$ s. The unique optimum therefore has two intermediate turns and six switches. The supporting-plane estimate gives
\begin{equation}\label{eq:cert}
 \boxed{\,1.84088327470428\ \mathrm{s}<T_{\min}<1.84088327470429\ \mathrm{s}\,}.
\end{equation}

\begin{table}[!htbp]
\centering
\caption{Certified switches of the fastest transfer from $-60^\circ$ to $15^\circ$. The initial length is $1$ m. The two intervening turns occur at the signed angles $+34.60177^\circ$ and $-22.28581^\circ$; their amplitudes in the optimization are nonnegative.}
\label{tab:example}
\small
\renewcommand{\arraystretch}{1.0}
\begin{tabular}{@{}crrrr@{}}
\toprule
Switch & Time (s) & Angle (deg) & $p$ ($\mathrm{m^2\,s^{-1}}$) & New length (m)\\
\midrule
1 & 0.074826 & $-58.6405$ & $0.63276$ & 0.5\\
2 & 0.420106 & $27.1663$ & $1.14282$ & 1.0\\
3 & 0.717494 & $33.6363$ & $-0.43063$ & 0.5\\
4 & 1.049721 & $-18.3132$ & $-0.68691$ & 1.0\\
5 & 1.325889 & $-21.6027$ & $0.29566$ & 0.5\\
6 & 1.654018 & $12.5295$ & $0.44863$ & 1.0\\
\bottomrule
\end{tabular}
\end{table}

\begin{figure}[!t]
\centering
\includegraphics[width=.90\linewidth]{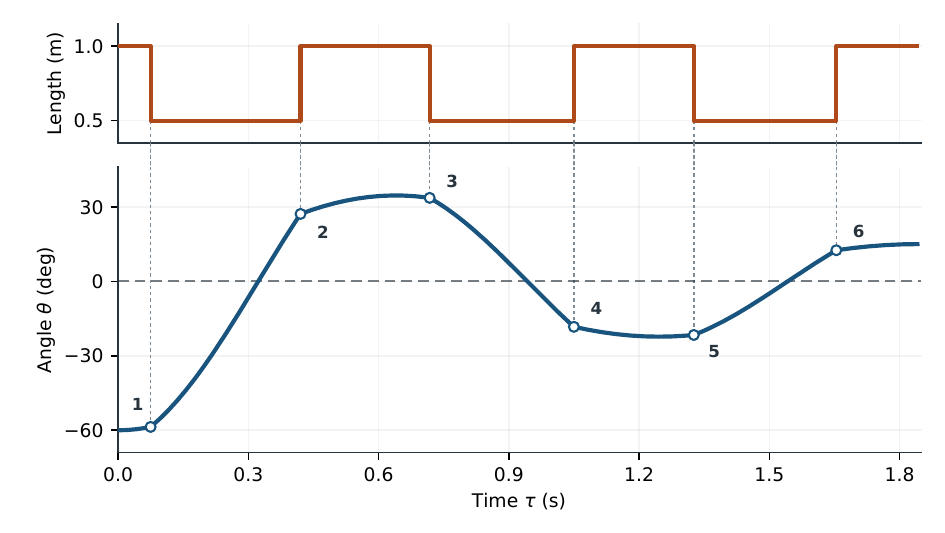}
\caption{A separate six-switch example, with $s=0.5$ m, $L=1$ m and
transfer from $-60^\circ$ to $15^\circ$ at rest. Length and angle are shown
on a common time axis. Open circles numbered
1--6 mark the length changes. The vertical guides connect each change
in length to its position on the angle trace. The angle crosses the
dashed $\theta=0$ line three times.}
\label{fig:time}
\end{figure}

\begin{figure}[!t]
\centering
\includegraphics[width=.90\linewidth]{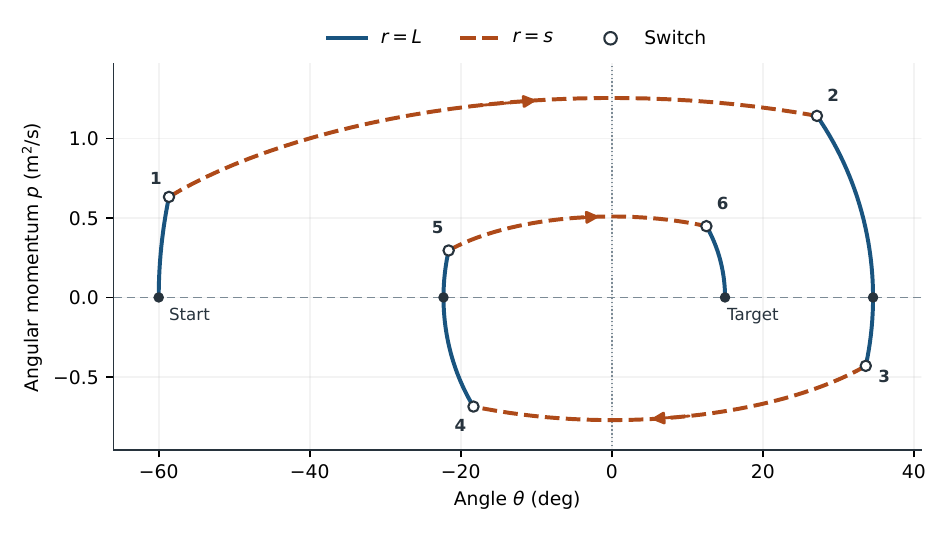}
\caption{Phase portrait of the six-switch transfer in Fig.~\ref{fig:time},
not the tie example of Fig.~\ref{fig:tiephase}. Arrows mark
the direction of motion on the three passages. Filled dots indicate
rest states. Switches 1--6 match Fig.~\ref{fig:time}; both $\theta$ and
$p$ are continuous at a switch, while the angular velocity jumps.}
\label{fig:phase}
\end{figure}

A bound on the minimum time alone need not locate the switches. To verify the rounded entries of Table~\ref{tab:example}, we also enclose the five optimal coordinates by checking the signs of the derivatives on opposite faces of a small box (Appendix~\ref{app:cert}).
Figures~\ref{fig:time} and~\ref{fig:phase} show the feasible reference used to
construct the box. As a separate forward check, we integrated
\eqref{eq:sys} and changed the length at each unrounded reference angle
with the sign of $\dot\theta$ specified at each crossing.
In particular, switch 3 is on the decreasing-angle branch and switch 5
on the increasing-angle branch. The calculation carries the
same $(\theta,p)$ across each length change and stops at the next
$p=0$ event after the last switch. The six event times and momenta, the
total time, and the terminal angle agreed with the reference trajectory
within \(10^{-9}\) in SI units (angles in radians) at both solver
tolerances. The supplied \texttt{pendulum\_ode\_checks.py} reproduces
this check. It tests the trajectory, not its global optimality; the
latter follows from Theorem~\ref{th:global} and Appendix~\ref{app:cert}.

\section{Experiments and a finite-rate benchmark}
\label{sec:experiment}
Fern\'andez Guasti~\cite{FG} measured the horizontal oscillation amplitudes
before and after shortening a pendulum from \(1.30\) to \(0.65\) m.
These are measurements across a change of length, not a timed transfer to
a prescribed rest angle. We first compare the measured amplitudes with a
constraint of the frictionless model that does not require the length history.

For an absolutely continuous length law, differentiating the dimensionless
energy \(J\) from the proof of Theorem~\ref{th:reach} gives
\[
 \dot J=-3\frac{\dot r}{r}\bigl(J-(1-\cos\theta)\bigr).
\]
On any monotone shortening, \(0\le J-(1-\cos\theta)\le J\).
Integration yields \(1\le J_{\rm after}/J_{\rm before}\le
(r_{\rm before}/r_{\rm after})^3\) for a nontrivial oscillation.
The same inequalities hold across monotone sequences of length jumps by
\eqref{eq:jump}. In Fig.~4 of~\cite{FG}, the measured amplitudes are \(21.8\)
and \(16.7\) cm. On the reported lower-half-plane oscillations, the turning
angle \(\phi\) follows from the horizontal amplitude \(X=r\sin\phi\). Thus the measured quantities give
\[
 \frac{J_{\rm after}}{J_{\rm before}}
 =\frac{1-\sqrt{1-(0.167/0.65)^2}}
        {1-\sqrt{1-(0.218/1.30)^2}}
 \simeq 2.37,\qquad 1\le 2.37\le 8.
\]
This is a necessary consistency check, not a prediction of this trial:
the bound uses neither the rate nor the phase of shortening.

For slow shortening at small amplitude, the approximate angular energy at
a turn is \(\mathcal E_\theta=\tfrac12gr\phi^2\) per unit mass and
the local angular frequency is \(\omega=\sqrt{g/r}\). Thus the adiabatic
action \(\mathcal E_\theta/\omega\) is proportional to \(r^{3/2}\phi^2\).
Since \(X\simeq r\phi\), the slow-limit prediction is
\[
 \frac{X_{\rm after}}{X_{\rm before}}\simeq
 \left(\frac{r_{\rm after}}{r_{\rm before}}\right)^{1/4}
 =2^{-1/4}\simeq0.841 .
\]
For the \(21.8\) cm initial amplitude of Fig.~4 this gives an adiabatic
reference of \(18.3\) cm, not the \(16.7\) cm measured in that example
(the measured ratio is \(0.766\)). The closer comparison is with the
slow runs 5 and 6 in Fig.~5: their plotted ratios are about \(0.83\)
and \(0.81\), with a reported amplitude-ratio uncertainty scale of
about \(0.03\). The fourth-root law is the adiabatic prediction plotted
in~\cite{FG}, not a new result of this paper. The measurements were taken
before and after shortening; they do not resolve the actual length
history during the pull and do not test an instantaneous switch or
a minimum-time rest-to-rest transfer.

\paragraph{Matched numerical comparison.}
A separate simulation illustrates the effect of finite radial speed.
Both policies take the pendulum from \(-60^\circ\) to \(60^\circ\) at rest,
with initial and final length \(1\) m, zero endpoint radial velocities,
\(0.5\le r\le1\) m, and \(|\dot r|\le1\,{\rm m\,s^{-1}}\).
The reference is the fixed \(1\) m rod, the only constant-length policy
with these endpoint lengths. The variable policy starts shortening at
\(0.05\) s, changes length from \(1\) to \(0.8\) m over \(0.3\) s according
to the cubic \(3u^2-2u^3\), where \(u\) is the elapsed fraction of the ramp,
and holds \(0.8\) m until the bottom crossing. It reflects this length law
in time about the crossing. By reflection and time reversal, the second
half ends at the required angle and zero momentum. Integrating
\eqref{eq:sys} gives \(0.9216\) s, versus \(1.0764\) s at fixed length,
a \(14.4\%\) reduction in the model. The ramp reaches the allowed
speed exactly, since \(\max_{0\le u\le1}6u(1-u)=3/2\).
For a strict-margin check under the same \(1\,{\rm m\,s^{-1}}\) bound,
lengthen the ramp to \(6/19\) s so that the peak speed is
\(0.95\,{\rm m\,s^{-1}}\), with all other settings unchanged.
This gives \(0.9234\) s, still \(14.2\%\) less than the constant-length
time. The script \texttt{pendulum\_ode\_checks.py}
reproduces both calculations. This is an achievable simulated
transfer, not a finite-rate optimum and not an experimentally measured
speed-up. The published measurements did not use these endpoint
conditions or time either of these policies.

\section{Conclusion}
The main result is a constructive characterization of every globally time-optimal rest-to-rest control for the variable-length pendulum, for distinct nonzero rest angles at or below the horizontal. A chord inequality gives the fastest length profile at prescribed bottom momentum by comparing physical time directly, not just necessary extremals. With complete rotations excluded and intermediate turns confined, the minimum-time problem reduces to a finite comparison of strictly convex problems. Each admissible passage count gives a unique fastest control, and every global minimizer is one of these controls.

The main consequence is that the fewest switches needed to reach a rest state do not determine the switching complexity of the fastest transfer. Using the elementary reachability count only as a baseline, we show that the gap can be arbitrarily large: for a family reachable with a single switch, every fastest control uses a logarithmically growing number of switches as the short-to-long length ratio tends to zero. A separate consequence is global nonuniqueness. The strict comparison of direct and longer routes yields a parameter choice with a unique target at which the two-switch and six-switch controls are simultaneously optimal. At that target there is no third minimizer. The interval calculation locates the target; it is not the reason the two controls are optimal.

These results apply to the model with unrestricted length-change rates and with angles taken modulo a full turn. Fixing a winding number removes the rotation shortcut, and bounding the rate changes which momentum profiles can be realized. Published shortening experiments check amplitude changes rather than minimum transfer time. The finite-rate example here is a numerical benchmark, not a proof of finite-rate optimality.

\appendix
\section{Proof of the Hessian bounds}\label{app:hessian}
We retain the notation of \eqref{eq:uv}--\eqref{eq:derivatives} and work at $0<\mathsf{a}\le1/2$ and $k<w<1$. Put
\[
 q_s=\mathsf{a}u^2,\quad Q=\frac{q_s}{2(1-q_s)},\quad
 C_A=\frac{A_{xx}}{\Pi Q},\qquad C_B=\frac{B_{xx}}{\Pi Q},\qquad \delta=w-c .
\]
Both $C_A$ and $C_B$ are positive. The identities
\[
 \frac{\Pi_x}{\Pi}=Q,\qquad
 \frac{\Pi_y}{\Pi}=\frac w2
  \left(\frac1{1-w}-\frac1{w-k}-\frac{\mathsf{a}}{D(1-q_s)}\right)
\]
and \eqref{eq:derivatives} give the exact matrix
\begin{equation}\label{eq:hessian}
 \frac{\nabla^2\HH}{\Pi Q}=
 \begin{pmatrix}C_A+C_B& C_B+\delta\\ C_B+\delta & C_B+M\end{pmatrix},
 \qquad
 M=\frac{n}{Q}-\frac{w^2-2cw+c}{1-w},
\end{equation}
where
\[
 n=\frac{w\{(1+k-2c)w+(1+k)c-2k\}}{2(1-w)(w-k)} .
\]
The affine expression in braces takes the positive values $(1-k)(c-k)$ and $(1-k)(1-c)$ at $w=k$ and $w=1$. Thus $n>0$, and $M$ decreases as $\mathsf{a}$ increases at fixed $w$.

\subsection*{A lower bound for the last diagonal term}
Write $\zeta=(w-k)/(1-w)>0$ and $C_\beta=1+\beta+\beta^2$. Substitute $w=(k+\zeta)/(1+\zeta)$ and $q_s=1/[2(1+\zeta)]$ at $\mathsf{a}=1/2$ in \eqref{eq:hessian}. Collecting powers gives
\[
 M\big|_{\mathsf{a}=1/2}=w-k+
 \frac{\beta^5(1+3\zeta)+2\beta^2 C_\beta\zeta^2+2(1+\beta)\zeta^3}{C_\beta\zeta}.
\]
Since $D\zeta-(w-k)=D\zeta^2/(1+\zeta)$ and $2(1+\beta)/C_\beta>1>D$,
\begin{equation}\label{eq:M}
 M>D\zeta+\frac{\beta^5}{C_\beta\zeta}.
\end{equation}
In particular $M>w-k>w-c$. Subtracting the last diagonal entry from the off-diagonal entry of \eqref{eq:hessian} gives $h_{x\ell}=\Pi Q(\delta-M)<0$.

\subsection*{Positive determinant for \texorpdfstring{$w\ge c$}{w at least c}}
On $u\le z\le1$, $f_{xx}(z)\ge f_x(z)\ge f_x(u)=f(u)Q$. Integrating against $(1-z^2)^{-1/2}$ over $[u,1]$ and using $\arccos u=\arcsin v\ge v$ gives
\[
 C_A\ge2Duv\arccos u\ge2Du v^2=2u(w-k).
\]
Since $u^2=1/(1+\zeta)$, $uD\zeta=(w-k)/u\ge w-k$. Equation~\eqref{eq:M} gives $C_A M>2(w-k)^2>\delta^2$.
The matrix with rows $(C_A,\delta)$ and $(\delta,M)$ is positive definite. Adding $C_B$ times the all-ones matrix preserves positive definiteness.

\subsection*{Positive determinant for \texorpdfstring{$w<c$}{w below c}}
Set $\delta_{\rm neg}=c-w>0$ and $R=v/\sqrt w$. Then $0<R<1$ and $k/\zeta=R^{-2}-1$. Since $\beta^5/C_\beta=k(c-k)/D$, \eqref{eq:M} implies $M>\delta_{\rm neg} k/\zeta$.
For the second integral use
\[
 \int_0^u f_{xx}(z)\dd z\ge \frac{u}{3}f_x(u)
                              =\frac{u}{3}f(u)Q .
\]
Indeed, in the binomial expansion of $f$, applying $\partial_x^2$ to a term of degree $j$ in $\mathsf{a}$ multiplies it by $j^2$. Integration contributes $u/(2j+1)$ relative to its value at $u$, and $j^2/(2j+1)\ge j/3$ for $j\ge1$. All coefficients are nonnegative and the series converge uniformly here. Using $(w-kz^2)^{-1/2}\ge w^{-1/2}$ gives
\[
 C_B\ge\tfrac23 c(1-w)R\ge\tfrac23 \delta_{\rm neg}R.
\]
The determinant of the matrix in \eqref{eq:hessian} therefore satisfies
\[
 C_A(C_B+M)+C_B(M+2\delta_{\rm neg})-\delta_{\rm neg}^2
 >\delta_{\rm neg}^2\left[\tfrac23(R+R^{-1})-1\right]>0 .
\]
This proves both Hessian assertions of Theorem~\ref{th:convex} for every length ratio.

\section{Numerical certificates}\label{app:cert}
The computations below use fixed decimal inputs and interval arithmetic.
To verify the bounds with \texttt{mpmath} at 300 decimal digits, run
\texttt{python3 pendulum\_tie\_uniqueness.py}.
The separate script \texttt{pendulum\_ode\_checks.py} uses NumPy and SciPy
to integrate the equations of motion and check the rate-limited examples.

\subsection*{Reference point and supporting plane}
Times in this subsection are in seconds. For the asymmetric example, $\mathsf{a}_0=1/4$ and $\mathsf{a}_3=(4-\sqrt6-\sqrt2)/8$. Use the following terminating decimals as exact inputs, with $e_i=p_i^2/(4gL^3)$ at the three crossings.
\begin{equation}\label{eq:ref}
 \begin{aligned}
 \mathsf{a}_1&=0.088440562688477294304187, &\mathsf{a}_2&=0.037348177187774806975360,\\
 e_1&=0.040177954671183582480183, &e_2&=0.015190143043442939084730,\\
 e_3&=0.006617733818645959768996 .
 \end{aligned}
\end{equation}
Let $Z=(x_1,x_2,\ell_1,\ell_2,\ell_3)$ and let $F_{\rm time}(Z)$ be the objective in \eqref{eq:program} multiplied by $\sqrt{L/g}$, in seconds. Denote the log coordinates of \eqref{eq:ref} by $Z_0$. Every feasible $Z$ lies in $[-12,0]^5$, since $\mathsf{a}_i\ge k^3\mathsf{a}_A$, $e_i\ge k^4\mathsf{a}_A=2^{-14}>\exp(-12)$.
Convexity implies
\begin{equation}\label{eq:tangent}
 F_{\rm time}(Z_0)-12\|\nabla F_{\rm time}(Z_0)\|_1
 \le T_{\min}\le F_{\rm time}(Z_0).
\end{equation}
Each half contributes $\HH_x-\HH_y$ to its variable log amplitude and $\HH_y$ to its log bottom value, before time conversion.
The six ratios lie strictly in $(k,1)$ and the interval calculation gives
\[
 \begin{aligned}
 1.84088327470428527328711
 &<F_{\rm time}(Z_0)<1.84088327470428527328712,\\
 &\|\nabla F_{\rm time}(Z_0)\|_1<5\cdot10^{-23}\ {\rm s}.
 \end{aligned}
\]
The looser outward rounding in \eqref{eq:cert} follows directly from \eqref{eq:tangent}.

\subsection*{Interval evaluation}
The implementation encloses arithmetic operations with outward interval
rounding. It evaluates $\arcsin z$ on the required nonnegative range as
$\operatorname{atan2}(z,\sqrt{1-z^2})$. The widths for the two integrals are
evaluated as $\arcsin v$ and $\arcsin\chi$, respectively; the first avoids a
subtraction of nearly equal angles at small $v$.

For each integral in \eqref{eq:ell}, let $m$ be its parameter and $[\phi_-,\phi_+]$ its integration interval. Define $I_j=m^j\int_{\phi_-}^{\phi_+}\sin^{2j}t\dd t$. Integration by parts gives
\[
 I_0=\phi_+-\phi_-,\qquad
 2jI_j=(2j-1)mI_{j-1}
       -m^j[\sin^{2j-1}t\cos t]_{\phi_-}^{\phi_+} .
\]
The series has terms $4^{-j}\binom{2j}{j}I_j$, with the extra factor $\sqrt\beta$ for $B$. A log-$\mathsf{a}$ derivative at fixed $w$ multiplies each term by $j$. As $m\sin^2 t\le1/2$ and $\phi_+-\phi_-<2$, after retaining $j=0,\ldots,n-1$ the respective tails are at most $4\,2^{-n}$ and $4(n+1)2^{-n}$. We take $n=96$.
When $m>1$, the forward recurrence can amplify an inherited
perturbation by up to a factor $m$ per step (about $10^{54}$ over 96
steps for $m\simeq3.635$ in the $\lambda=1$ row); we therefore use
300-digit outward-rounded interval arithmetic and check the resulting
enclosures.
The script \texttt{pendulum\_tie\_uniqueness.py} brackets the symmetric root by opposite signs of $\HH_y$ at $e=0.05914546923122617170$ and $0.05914546923122617171$.

\subsection*{Enclosing the optimal switching states}
In the original positive coordinates let $\mathbf{b}_{\rm ref}=(\mathsf{a}_1,\mathsf{a}_2,e_1,e_2,e_3)$ be the vector in \eqref{eq:ref}. Set $\boldsymbol{\kappa}=(18,20,7,21,15)$ and form the componentwise bounds
\[
 b_j^\pm=(\mathbf{b}_{\rm ref})_j(1\pm10^{-19}\kappa_j),\qquad
 Z^\pm_j=\log b_j^\pm .
\]
Interval evaluation verifies feasibility throughout this box. All five components of $\nabla F_{\rm time}(Z^-)$ are below $-8\cdot10^{-20}$ s and all five at $Z^+$ exceed $8\cdot10^{-20}$ s.
Every off-diagonal Hessian entry is nonpositive, because each half contributes either zero or a positive multiple of $h_{x\ell}<0$.
Consequently, on the lower face for coordinate $j$, its partial derivative is at most the value at $Z^-$, and on the upper face it is at least the value at $Z^+$. The minimum on the box must be interior and is therefore the unique global minimum by convexity.
Evaluating \eqref{eq:ell}, \eqref{eq:angles} and \eqref{eq:times} over the box verifies the reported rounding. At a switch, $|p|=2\sqrt{gL^3\mathsf{a}}\,v$ follows from \eqref{eq:profile}, with $v$ as in \eqref{eq:uv}.

\subsection*{Enclosing the target angle}
For Proposition~\ref{prop:tie} set $\beta=1/16$, $\mathsf{a}_0=1/4$ and
$\mathsf{a}_N=\lambda^3/4$. Write $V_N(X)=\T_N$ at $X=\log\lambda$, so that $V_N(X)=W_N(x_A+3X)$ in the notation of Lemma~\ref{lem:singlecross} and $\Delta_{13}(\lambda)=V_1(\log\lambda)-V_3(\log\lambda)$.
The four evaluations at $\lambda=0.100123$ and $0.100124$ suffice for
\eqref{eq:tiebracket}. The other eight provide an independent check of
the crossing using convexity. Table~\ref{tab:tiepoints} lists the trial points
for the supporting planes. Read $\lambda$, $\mathsf{a}_i$ and $e_i$ as exact decimals.
For $N=1$ the only free coordinate is $\ell_1=\log e_1$.
For $N=3$ take componentwise logarithms of $(\mathsf{a}_1,\mathsf{a}_2,e_1,e_2,e_3)$.

Let $F_N$ be the dimensionless objective in \eqref{eq:program} at fixed
$\lambda$, and write $Z_0$ for the log coordinates of a table entry.
The inputs satisfy $\mathsf{a}_i\le1/4$ and $k<e_i/\mathsf{a}_j<1$ for both $j=i-1,i$.
Every feasible log coordinate lies in $[-50,0]$, since
$k=2^{-12}$ and $k^4\mathsf{a}_A=2^{-50}>\exp(-50)$. Thus
$\|Z-Z_0\|_\infty\le50$ for every feasible $Z$. The supporting plane
at $Z_0$ and feasibility of $Z_0$ give
\begin{equation}\label{eq:tiebound}
 F_N(Z_0)-50\|\nabla F_N(Z_0)\|_1
 \le V_N(\log\lambda)\le F_N(Z_0).
\end{equation}
The gradient uses the log derivatives in \eqref{eq:derivatives} as in
\eqref{eq:tangent}, with time scale one. For each of the twelve points,
the interval recurrence above gives
\[
 |F_N(Z_0)-\widehat V_N|<5\cdot10^{-11},\qquad
 \|\nabla F_N(Z_0)\|_1<6\cdot10^{-13},
\]
where $\widehat V_N$ is the tabulated value. Consequently $|V_N(\log\lambda)-\widehat V_N|<10^{-10}$.

\begin{center}
\begin{minipage}{\linewidth}
\makeatletter\def\@captype{table}\makeatother
\caption{Exact inputs for the tie certificate. Each $\widehat V_N$ approximates
the dimensionless minimum $V_N(\log\lambda)$ with absolute error below
$10^{-10}$. For $N=3$, combine the two rows with the same $\lambda$.}
\label{tab:tiepoints}
\footnotesize
\renewcommand{\arraystretch}{1.08}
\begin{tabular*}{\linewidth}{@{\extracolsep{\fill}}lrr@{}}
\toprule
\multicolumn{3}{@{}l}{\textbf{One passage}}\\[2pt]
$\lambda$ & $e_1$ & $\widehat V_1$ \\
\midrule
0.09 & 0.000067817109592868788 & 0.9982745460 \\
0.095 & 0.000069369288275794043 & 0.9397615743 \\
0.100123 & 0.000071057403782039306 & 0.8884787417 \\
0.100124 & 0.00007105774275037403 & 0.8884694523 \\
0.11 & 0.000074579096322078343 & 0.8077311477 \\
0.12 & 0.000078481350010797116 & 0.7433069805 \\
1 & 0.00088749856867386973 & 0.2715863651 \\
\bottomrule
\end{tabular*}
\par\medskip
\begin{tabular*}{\linewidth}{@{\extracolsep{\fill}}lrrr@{}}
\toprule
\multicolumn{4}{@{}l}{\textbf{Three passages}}\\[2pt]
$\lambda$ & $\mathsf{a}_1$ & $\mathsf{a}_2$ & $\widehat V_3$ \\
\midrule
0.08 & 0.019041534098191933 & 0.0015568161779105428 & 0.9167160407 \\
0.09 & 0.021215806716534287 & 0.0019589647406219927 & 0.9014813297 \\
0.100123 & 0.023375375335317389 & 0.002410103023630079 & 0.8884783209 \\
0.100124 & 0.023375586644788185 & 0.0024101497480006821 & 0.8884771370 \\
0.11 & 0.02544331033230678 & 0.0028921067885826525 & 0.8776101200 \\
\midrule
$\lambda$ & $e_1$ & $e_2$ & $e_3$ \\
\midrule
0.08 & 0.00028573406958393274 & 0.000022487768567425458 & 0.0000018433211440963278 \\
0.09 & 0.00029923341438360473 & 0.000026464691194023288 & 0.0000024526134754608764 \\
0.100123 & 0.00031193601157838231 & 0.000030651102410457842 & 0.0000031758747422291402 \\
0.100124 & 0.00031193722341287807 & 0.000030651523395896795 & 0.0000031759516391965516 \\
0.11 & 0.00032352939091896178 & 0.000034876019291473126 & 0.000003989314688806964 \\
\bottomrule
\end{tabular*}
\end{minipage}
\end{center}

The error in each difference of two tabulated times is less than
$2\cdot10^{-10}$. Subtracting $\widehat V_3$ from $\widehat V_1$ at the bracket endpoints gives
\[
\begin{aligned}
 \Delta_{13}(0.100123)&>0.8884787417-0.8884783209-2\cdot10^{-10}
                  =4.206\cdot10^{-7},\\
 \Delta_{13}(0.100124)&<0.8884694523-0.8884771370+2\cdot10^{-10}
                  =-7.6845\cdot10^{-6}.
\end{aligned}
\]
The map $\theta_B=2\arcsin(\lambda^{3/2}/2)$ sends this bracket into
$(1.81527^\circ,1.81530^\circ)$, proving \eqref{eq:tiebracket}.

\subsection*{Independent check using convexity}
The table also verifies uniqueness on $\beta\le\lambda\le1$ using
only convexity of $V_1,V_3$ and the uniform three-passage bound.
Indeed the feasible set in the log variables and $X$ is convex, and the
objective is jointly convex by Theorem~\ref{th:convex}. Interpolating
minimizers shows that each $V_N$ is convex. Denote its secant slopes by
\[
 \Sigma_N(\lambda_1,\lambda_2)=\frac{V_N(\log\lambda_2)-V_N(\log\lambda_1)}{\log(\lambda_2/\lambda_1)}
 \qquad(\beta\le\lambda_1<\lambda_2\le1).
\]
Using the tabulated values, whose differences have error below
$2\cdot10^{-10}$, in the numerator gives
\[
 \Sigma_1(0.09,0.095)<-1,\qquad
 \Sigma_1(0.11,0.12)<-0.70,\qquad
 \Sigma_3(0.08,0.09)>-0.14 .
\]
For $0.09\le\lambda_1<\lambda_2\le0.11$, monotonicity of convex secants therefore gives
$\Sigma_1(\lambda_1,\lambda_2)-\Sigma_3(\lambda_1,\lambda_2)<-0.56$, so $\Delta_{13}$ is strictly
decreasing there. The two certified signs imply exactly one crossing on
this interval.

For $\beta\le\lambda\le0.09$ the first secant and the bound
$V_1(\log0.09)>0.998$ imply
$V_1(X)>0.998-(X-\log0.09)$. By convexity $V_3$ lies below the chord
joining the upper bounds $1.11$ at $\beta$ and $0.902$ at $0.09$.
The first bound follows from the estimate in Proposition~\ref{prop:tie}
before rational rounding, since
$2\sqrt3(3/(2\sqrt{63})+\pi/24)<1.11$.
The lower line for $V_1$ exceeds the chord at both endpoints since
$0.998+\log(0.09/\beta)>1.11$ and $0.998>0.902$.
Hence $V_1>V_3$ throughout.

For $0.11\le\lambda\le1$ the third secant gives
$V_3(X)>0.877-0.14(X-\log0.11)$. This lower line exceeds the
chord joining the bounds $0.808$ and $0.272$ for $V_1$ because
$0.877>0.808$ and $0.877+0.14\log0.11>0.272$. Hence $V_3>V_1$
throughout. These comparisons recover the unique crossing on
$[\beta,1]$ independently of Lemma~\ref{lem:singlecross}.

\end{document}